\documentclass[11pt,a4paper]{article}
\usepackage[T1]{fontenc}
\usepackage[utf8]{inputenc}
\usepackage{lmodern}
\usepackage[margin=27mm,top=25mm,bottom=27mm]{geometry}
\usepackage{amsmath,amssymb,amsthm}
\usepackage{graphicx,booktabs,array,tikz}
\usepackage{microtype}
\usepackage{algpseudocode}
\usepackage[hidelinks]{hyperref}
\hypersetup{
  pdftitle={Determining the Vertex Folkman Number F\string_v(2\string^5; K\string_4-e)},
  pdfauthor={Xiaodong Xu and Zehui Shao},
  pdfsubject={Combinatorics and graph coloring},
  pdfkeywords={vertex Folkman number, chromatic number, critical graph, exhaustive search}
}
\newtheorem{theorem}{Theorem}[section]
\newtheorem{proposition}[theorem]{Proposition}
\newtheorem{lemma}[theorem]{Lemma}
\newtheorem{corollary}[theorem]{Corollary}
\theoremstyle{definition}
\newtheorem{definition}[theorem]{Definition}
\newtheorem{computation}[theorem]{Computational result}
\theoremstyle{remark}

\newcommand{\dd}{\mathrm{d}}
\newcommand{\cones}{\mathcal{C}}
\newcommand{\col}{\varphi}
\newcommand{\file}[1]{\path{#1}}
\newcounter{algno}
\newenvironment{pseudocode}[2]{%
  \par\medskip\noindent\begin{minipage}{\linewidth}
  \refstepcounter{algno}\label{#1}\small
  \hrule\smallskip\textbf{Algorithm \thealgno.}\enspace #2\par\smallskip\hrule
  \begin{algorithmic}[1]}{%
  \end{algorithmic}\hrule\end{minipage}\par\medskip}
\title{\bfseries Determining the Vertex Folkman Number\\[2pt] $F_v(2^5;K_4-e)$}
\author{%
  Xiaodong Xu$^{1}$ \qquad Zehui Shao$^{2}$\\[6pt]
  \small $^{1}$Guangxi Academy of Sciences, Nanning, Guangxi 530007, China\\
  \small \href{mailto:xxdmaths@sina.com}{\texttt{xxdmaths@sina.com}}\\[4pt]
  \small $^{2}$Institute of Computing Science and Technology, Guangzhou University,\\
  \small Guangzhou 510006, China\\
  \small \href{mailto:zshao@gzhu.edu.cn}{\texttt{zshao@gzhu.edu.cn}}}
\date{}

\begin{document}
\maketitle

\begin{abstract}
Every graph on at most 24 vertices in which no two triangles share an
edge admits a proper five-coloring. Combining this lower bound with
the upper bound of Hassan et al., we obtain the exact vertex Folkman
number $F_v(2^5;K_4-e)=25$. In our computer-assisted proof, deleting a
maximum independent set from a smallest counterexample leaves a
five-chromatic graph on 16, 17, or 18 vertices. To restore the deleted
vertices, we use a proper coloring of each partial graph to restrict
the next choice of neighborhood. A related test using all proper
four-colorings generates the critical graphs needed in the search.
After excluding orders 22 and 23, we exhaust 708,854 tasks at order 24.
For the known 25-vertex graph, we use four binary coordinates to
determine its automorphism group and reduce the five-coloring test
to eleven list-coloring problems.
\end{abstract}

\noindent{\small\textbf{Keywords.} Vertex Folkman number, graph coloring, critical graph, exhaustive search.\\
\textbf{Mathematics Subject Classification (2020).} 05C15, 05C55, 05C30.}

\section{Introduction}\label{sec:intro}

How small can a graph be if it needs six colors and no two of its
triangles share an edge? The answer measures how a local restriction
on triangles limits the chromatic number of a small graph. Two
triangles sharing an edge form a \emph{diamond} $J_4=K_4-e$, obtained
by deleting one edge from the complete graph $K_4$. We call a graph
\emph{$H$-free} if it contains no copy of $H$ as a subgraph. In
particular, a $J_4$-free graph cannot contain $K_4$.

The question belongs to the study of vertex Folkman numbers, which grew
out of Folkman's work on monochromatic cliques~\cite{Folkman1970}.
For graphs $H_1,\ldots,H_r$ and $H$, write
$G\to(H_1,\ldots,H_r)_v$ if every assignment of colors $1,\ldots,r$
to the vertices of $G$ gives a copy of some $H_i$ all of whose
vertices have color $i$. The generalized vertex Folkman number
$F_v(H_1,\ldots,H_r;H)$ is the least order of an $H$-free graph
with this property, when such a graph exists~\cite{Xu2018,Hassan2023}.
Here the order is the number of vertices, $K_s$ denotes the complete
graph of order $s$, and $2^r$ in a target list denotes $r$ copies
of $K_2$. A coloring is proper if adjacent vertices have different
colors. Since the chromatic number $\chi(G)$ is the least number of
colors in a proper coloring,
\begin{equation}\label{eq:arrow}
  G\to(2^r)_v \quad\Longleftrightarrow\quad \chi(G)\ge r+1.
\end{equation}
In a smallest $H$-free graph satisfying \eqref{eq:arrow}, every vertex
deletion leaves an $r$-colorable graph. Giving the deleted vertex a new
color shows that $\chi(G)=r+1$.

The diamond lies between two familiar forbidden graphs. The smallest
six-chromatic $K_4$-free graph has 16 vertices~\cite{Lathrop2011},
while every six-chromatic triangle-free graph has at least 32
vertices~\cite{Goedgebeur2020}. For the diamond, Hassan et al.%
~\cite{Hassan2023} proved $F_v(2^3;J_4)=9$ and $F_v(2^4;J_4)=15$
and classified the graphs attaining both values. For five colors
they established the bounds
\begin{equation}\label{eq:oldbounds}
  22\le F_v(2^5;J_4)\le25.
\end{equation}
For the upper bound, they deleted two adjacent vertices from the
complement of the 27-vertex Schl\"afli graph. The same 25-vertex
graph occurs in the classification by Goedgebeur et al.~\cite{GHJM2023}
of critical graphs with no induced six-vertex path or diamond.
Recent work on mixed targets $K_2$ and $K_3$ treats up to four
vertex colors~\cite{Hassan2026}.

Why does the lower-bound argument stop at 21 vertices? Every
$J_4$-free graph of that order contains six pairwise nonadjacent
vertices. If the graph needs six colors, deleting these vertices
leaves a graph that needs at least five. The classification at order
15 leaves just five graphs to extend~\cite{Hassan2023}. At orders
22, 23, and 24, the same deletion leaves 16, 17, and 18 vertices,
respectively. A search must cover these larger graphs, including
those in which some vertex deletion preserves the chromatic number.

We exclude all three orders, raising the lower bound from 22 to 25.
Together with the upper bound in \eqref{eq:oldbounds}, this gives
\begin{equation}\label{eq:value}
  F_v(2^5;J_4)=25.
\end{equation}
The key choice is to delete a \emph{maximum} independent set, that is,
a largest set of pairwise nonadjacent vertices. Its size controls both
the degrees and the independent sets allowed when we put the vertices
back. At each step we find a proper five-coloring of the partial graph.
If the neighborhood of each vertex still to be added misses a color,
we can give that vertex a missing color. All these choices work
together because the new vertices are independent. Any extension requiring six colors must therefore add a
vertex whose neighborhood meets all five color classes.

\paragraph{Main contributions.}
\begin{enumerate}
\item \textbf{The exact threshold.}
We show that every $J_4$-free graph of order at most 24 is
five-colorable. Replacing $K_4$ by $J_4$ as the forbidden graph
raises the minimum order of a six-chromatic graph by nine. The
25-vertex example is at least seven vertices smaller than every
triangle-free six-chromatic graph.
\item \textbf{A complete extension search.}
We characterize which neighborhoods preserve both $J_4$-freeness
and the required independence number. The coloring test above
guides the search for extensions. Applied to all four-colorings, it
also tells us which extensions require five colors and lose that
property upon any vertex deletion. These two tests reduce the
order-24 computation to six families of tasks.
\item \textbf{A direct check of the known upper bound.}
We give binary coordinates for the graph used by Hassan et al.%
~\cite{Hassan2023}. Its automorphism group has order 384.
Graph symmetries and color permutations reduce the 126 possible
color patterns to eleven cases.
\end{enumerate}

Section~\ref{sec:structure} determines the possible sizes of the
deleted set. Sections~\ref{sec:extensions}--\ref{sec:computation}
develop the search and report its results. We verify the 25-vertex
example in Section~\ref{sec:witness} and complete the proof in
Section~\ref{sec:main}. The appendices give the certificates and
instructions for repeating the computations.

\newpage
\section{Structural reductions}\label{sec:structure}

All graphs are finite, simple, and undirected. Write $V(G)$ and
$E(G)$ for the vertex and edge sets of $G$, $n(G)=|V(G)|$ and
$e(G)=|E(G)|$ for their sizes, and $xy$ for the edge with ends
$x$ and $y$. For $U\subseteq V(G)$, let $G[U]$ be the subgraph
induced by $U$ and $G-U=G[V(G)\setminus U]$. We abbreviate
$G-\{v\}$ to $G-v$. The open neighborhood $N_G(v)$ consists of
the neighbors of $v$, and $N_G[v]=N_G(v)\cup\{v\}$.
We write $\dd_G(v)=|N_G(v)|$ and use $\delta(G)$ and $\Delta(G)$
for the minimum and maximum degrees. Subscripts are omitted when
the graph is clear. The independence number $\alpha(G)$ is the size
of a maximum independent set.

For a positive integer $k$, let $[k]=\{1,\ldots,k\}$.
A proper $k$-coloring is a map $\col:V(G)\to[k]$ with
$\col(x)\ne\col(y)$ for $xy\in E(G)$. Some colors may be unused.
We write $\col(U)=\{\col(u):u\in U\}$. A graph is $k$-chromatic
if $\chi(G)=k$, and is \emph{$k$-vertex-critical} if, in addition,
$\chi(G-v)=k-1$ for every vertex $v$. Throughout, criticality refers
to vertex deletion.

\subsection{Neighborhoods and degrees}

\begin{lemma}\label{lem:local}
A graph $G$ is $J_4$-free if and only if
\[
 |N_G(x)\cap N_G(y)|\le1\qquad\text{for every }xy\in E(G).
\]
In particular, $G[N_G(v)]$ has maximum degree at most one for every
vertex $v$.
\end{lemma}
\begin{proof}
The edge joining the two vertices of degree three in $J_4$ has two
common neighbors. In the other direction, an edge $xy$ with distinct common
neighbors $u,w$ gives the five edges
$xy,xu,xw,yu,yw$ of a $J_4$. The possible additional edge $uw$ does not
affect ordinary subgraph containment. Finally, if a vertex $x$ in
$N(v)$ had two neighbors there, the edge $vx$ would have two common
neighbors.
\end{proof}

\begin{lemma}\label{lem:degree}
Let $G$ be $J_4$-free and put $a=\alpha(G)$. Then
\[
\begin{aligned}
 \chi(G)\ge4&\ \Longrightarrow\ \Delta(G)\le2a-1,\\
 \chi(G)\ge5&\ \Longrightarrow\ \Delta(G)\le2a-2.
\end{aligned}
\]
\end{lemma}
\begin{proof}
A matching is a set of edges with pairwise disjoint endpoints.
By Lemma~\ref{lem:local}, $G[N(v)]$ consists of a matching and
isolated vertices. Choosing one endpoint per edge and all isolated
vertices gives an independent set of size at least
$\lceil\dd(v)/2\rceil$, so $\dd(v)\le2a$.

If $\dd(v)=2a$, the neighborhood must consist of $a$ disjoint
edges. A vertex $w$ outside $N[v]$ can meet at most one endpoint
of each edge, since $v$ is already a common neighbor of its ends.
Choosing a nonneighbor of $w$ from each edge and adding $w$ gives
$a+1$ independent vertices. It follows that $v$ is adjacent to
every other vertex. Two colors suffice for the matching and a
third for $v$, proving the first bound.

If $\dd(v)=2a-1$, there are $a-1$ disjoint edges on a set $A$
and one isolated vertex $u$ in $G[N(v)]$. Fewer edges would give
an independent set of size at least $a+1$ in $N(v)$.
Put $B=V(G)\setminus N[v]$. Every $w\in B$ is adjacent to $u$,
since otherwise $w$, $u$, and one nonneighbor of $w$ from each
edge in $A$ would be independent. Now $B\subseteq N(u)$, so
$G[B]$ is two-colorable. Use colors 1 and 2 on $A$, colors 3 and 4
on $B$, color 1 on $u$, and color 3 on $v$. This works because
$u$ has no neighbors in $A$ and $v$ has none in $B$.
The second bound follows.
\end{proof}

\newpage
\begin{lemma}\label{lem:delete}
Let $G$ be $k$-vertex-critical and let $S$ be a nonempty independent
set. Then $\chi(G-S)=k-1$ and $\delta(G)\ge k-1$.
Two nonadjacent vertices of $G$ cannot have comparable
neighborhoods under inclusion.
\end{lemma}
\begin{proof}
For $s\in S$, the graph $G-S$ is an induced subgraph of $G-s$, so it
is $(k-1)$-colorable. Coloring $S$ with one new color gives
$k\le\chi(G-S)+1$, proving equality. If a vertex had degree at most
$k-2$, some color would be available to it in any $(k-1)$-coloring
of its deletion. Finally, if $x,y$ are nonadjacent and
$N(x)\subseteq N(y)$, color $G-x$ with $k-1$ colors and give $x$ the
color of $y$. This again contradicts criticality.
\end{proof}

\subsection{Colorings that extend to all new vertices}

Let $B$ be $J_4$-free. An \emph{independent extension} adds pairwise
nonadjacent vertices to $B$. We call $B$ the \emph{base} and the
neighborhood $C\subseteq V(B)$ of a new vertex its \emph{cone},
following \cite{Hassan2023}. A cone is \emph{legal} if adding
that vertex alone preserves $J_4$-freeness.

\begin{definition}\label{def:universal}
A proper $k$-coloring $\col$ of $B$ is \emph{universal for independent
extensions} if $\col(C)\ne[k]$ for every legal cone $C$.
\end{definition}
Such a coloring extends to every $J_4$-free independent extension
of $B$. Give each new vertex any color missing from its cone.

\begin{lemma}\label{lem:universal15}
The three four-chromatic $J_4$-free graphs of order 9 admit universal
four-colorings. The five graphs of order 15 that are $J_4$-free and
five-chromatic admit universal five-colorings.
\end{lemma}
\begin{proof}
Hassan et al.~\cite{Hassan2023} classified both sets of graphs.
Table~\ref{tab:universal} gives the eight graphs and their colorings.
We check the colors at the ends of each edge and enumerate all
$2^{n(B)}$ subsets $C$ of each base. For each $C$, add one vertex
with neighborhood $C$ and use Lemma~\ref{lem:local} to test every
edge of the enlarged graph. Counting the empty cone, we obtain
$88,67,48$ legal cones for $B_1,B_2,B_3$ and
$292,341,390,439,393$ for $H_1,\ldots,H_5$, respectively.
Every legal cone misses a color in the corresponding row.
\end{proof}

\begin{corollary}\label{cor:alpha}
For every $J_4$-free graph $G$,
\begin{equation}\label{eq:alphaupper}
\begin{aligned}
 \chi(G)=5 &\quad\Longrightarrow\quad \alpha(G)\le n(G)-10,\\
 \chi(G)=6 &\quad\Longrightarrow\quad \alpha(G)\le n(G)-16.
\end{aligned}
\end{equation}
\end{corollary}
\begin{proof}
Write $k=\chi(G)-1$ and let $m=F_v(2^{k-1};J_4)$.
By \cite{Hassan2023}, the pairs $(k,m)$ are $(4,9)$ and $(5,15)$.
Delete a maximum independent set $S$ and let $B=G-S$. If $B$
were $(k-1)$-colorable, one more color on $S$ would give a
$k$-coloring of $G$. By \eqref{eq:arrow}, $n(B)\ge m$.
At equality, every deletion of a vertex from $B$ is
$(k-1)$-colorable, so $\chi(B)=k$. Lemma~\ref{lem:universal15}
then gives a $k$-coloring of $B$ that extends to $G$, again a
contradiction. We conclude that $n(G)-|S|=n(B)\ge m+1$.
\end{proof}

\subsection{The possible orders of the base}

The Ramsey number $R(H,K_t)$ is the least $N$ for which every
$H$-free graph on $N$ vertices has an independent set of size $t$.
We use the following values, listed in
\cite[Table~IIIa]{Radziszowski2026}. The first two are due to
Chv\'atal and Harary~\cite{Chvatal1972} and Bolze and Harborth~\cite{Bolze1981}.
Shetler et al.~\cite{Ramsey2012} confirmed the third by computation.
\begin{equation}\label{eq:ramsey}
 R(J_4,K_4)=11,\qquad R(J_4,K_5)=16,\qquad R(J_4,K_6)=21.
\end{equation}
In particular, every $J_4$-free graph of order at least 21 has six
pairwise nonadjacent vertices.

\begin{proposition}\label{prop:24}
Let $G$ be a smallest $J_4$-free graph that is not five-colorable,
with $n(G)\le24$. Then $G$ is six-vertex-critical. For a maximum
independent set $S$ of size $q$, the base $B=G-S$ is five-chromatic,
and $G$ and $B$ satisfy one of the rows in Table~\ref{tab:branches}.
\end{proposition}
\begin{proof}
By \eqref{eq:oldbounds}, $22\le n(G)\le24$. Every vertex deletion
is five-colorable, and the deleted vertex can receive a sixth color.
This proves criticality. By Lemma~\ref{lem:delete}, $\chi(B)=5$
and $\delta(G)\ge5$. Equations~\eqref{eq:alphaupper}
and~\eqref{eq:ramsey} give
\[
 6\le q\le n(G)-16,\qquad
 \alpha(B)\le\min\{q,n(B)-10\}.
\]
Apply Lemma~\ref{lem:degree} to $G$ and $B$ separately to obtain
$\Delta(G)\le2q-2$ and $\Delta(B)\le2\alpha(B)-2$.
\end{proof}

\begin{table}[htbp]
\centering
\caption{All branches for a smallest counterexample. The last column
bounds the degree of every vertex in the final graph $G$.}
\label{tab:branches}
\begin{tabular}{@{}cccccc@{}}
\toprule
$n(G)$ & $q$ & $n(B)$ & $\alpha(B)$ & $\Delta(B)$ & $\dd_G(v)$\\
\midrule
22 & 6 & 16 & $\le6$ & $\le10$ & $5$--$10$\\
23 & 6 & 17 & $\le6$ & $\le10$ & $5$--$10$\\
23 & 7 & 16 & $\le6$ & $\le10$ & $5$--$12$\\
\midrule
24 & 6 & 18 & $\le6$ & $\le10$ & $5$--$10$\\
24 & 7 & 17 & $\le7$ & $\le12$ & $5$--$12$\\
24 & 8 & 16 & $\le6$ & $\le10$ & $5$--$14$\\
\bottomrule
\end{tabular}
\end{table}

A vertex of $B$ may have lost several neighbors when we deleted $S$.
We therefore enforce the lower degree bound of five on the completed
graph. In particular, the last row permits degrees up to 14 in $G$,
even though every degree in $B$ is at most 10.

\section{Searching independent extensions}\label{sec:extensions}

Fix a $J_4$-free base $B$. Write $B(C_1,\ldots,C_q)$ for the
extension with new independent vertices $s_1,\ldots,s_q$ and
$N(s_i)=C_i\subseteq V(B)$. We first characterize the extensions
that preserve $J_4$-freeness and have independence number $q$.

\subsection{Two tests for a family of neighborhoods}

\begin{lemma}\label{lem:cones}
The extension $B(C_1,\ldots,C_q)$ is $J_4$-free if and only if it
satisfies all three conditions below.
\begin{enumerate}
\item Every vertex of $B[C_i]$ has degree at most one for every $i$.
\item $N_B(x)\cap N_B(y)=\varnothing$ for every
      $xy\in E(B[C_i])$ and every $i$.
\item $C_i\cap C_j$ is independent in $B$ whenever $i\ne j$.
\end{enumerate}
\end{lemma}
\begin{proof}
For a new edge $s_ix$, its common neighbors are exactly
$N_B(x)\cap C_i$, giving the first condition. For an old edge $xy$,
its set of common neighbors gains one vertex for each cone containing
both endpoints. Condition 2 prevents a new common neighbor when
there is already one in $B$. Condition 3 rules out two new common
neighbors. Lemma~\ref{lem:local} now gives both directions,
since there are no edges between
two added vertices.
\end{proof}

Two legal cones are \emph{compatible} if their intersection is
independent in $B$. Lemma~\ref{lem:cones} reduces the test for a
whole family to the individual tests and this pairwise test.

\begin{lemma}\label{lem:hall}
Put $h(T)=|\{i:C_i\cap T\ne\varnothing\}|$ for every independent
set $T$ in $B$. Then
\begin{equation}\label{eq:hall}
\begin{aligned}
 &\alpha\bigl(B(C_1,\ldots,C_q)\bigr)\le q\\
 &\quad\Longleftrightarrow\quad
 h(T)\ge|T|\text{ for every independent }T\subseteq V(B).
\end{aligned}
\end{equation}
Since the added vertices form an independent set of size $q$, these
conditions force equality.
\end{lemma}
\begin{proof}
Fix the intersection $T$ of an independent set with $V(B)$.
We can include exactly those new vertices whose cones avoid $T$.
The largest such set has size $|T|+q-h(T)$. Maximizing over $T$
proves the equivalence.
\end{proof}

For example, a single base vertex must belong to at least one cone.
Two nonadjacent base vertices must together meet at least two cones.
The test includes all independent sets, since removing a vertex
from a set can reduce the number of cones it meets by more than one.

\subsection{Pruning partial selections}\label{sec:prune}

The same tests will be used twice. To describe them, let $m$ denote
the number of vertices to add and let $d$ and $D$ be the lower and
upper bounds on final degrees. For the last extension in
Table~\ref{tab:branches}, $(m,d,D)=(q,5,2q-2)$. For the critical
graphs in Section~\ref{sec:cores} the lower bound is four.
Lemma~\ref{lem:delete} permits us to exclude any pair of cones
with one contained in the other, including equal cones. We use
$B(Q)$ for the extension specified by a set $Q$ of distinct cones.

Let $Q$ be the set of selected cones, $\mathcal A$ the set of
available cones, and $\ell=m-|Q|$ the number still to choose.
Every cone has size between $d$ and $D$. For a base vertex $v$ and
an independent set $T$ in $B$, define
\[
 d_Q(v)=\dd_B(v)+|\{C\in Q:v\in C\}|,\qquad
 h_Q(T)=|\{C\in Q:C\cap T\ne\varnothing\}|.
\]
The following rules define the operation \textsc{Prune} used below.
The base and $m,d,D$ are fixed during each search.
\begin{enumerate}
\item If $d_Q(v)>D$, reject the node. If $d_Q(v)=D$, remove
all available cones containing $v$.
\item For each vertex $v$, at least $d-d_Q(v)$ further cones
must contain $v$. For each independent $T$, at least $|T|-h_Q(T)$
further cones must meet $T$. Ignore nonpositive requirements.
\item For either kind of requirement, reject the node when the
required number exceeds $\ell$ or the number of available cones
that can meet it. If the required number equals $\ell>0$, each
remaining cone must contribute to the count. Remove those that cannot.
\end{enumerate}
Repeat until no cone is removed. Reject if $|\mathcal A|<\ell$.
Each new vertex can contribute at most one to any one count.
This proves that the rules preserve every feasible completion.
At $\ell=0$ they check all final degrees and the inequalities
in \eqref{eq:hall}.

\subsection{Branching on a coloring}

A cone $C$ is \emph{rainbow} for a proper $k$-coloring $\col$
when $\col(C)=[k]$. A color may occur more than once in $C$.

\begin{lemma}\label{lem:rainbow}
Let $\col$ be a proper five-coloring of $B(Q)$. Any completion
using cones from $\mathcal A$ and requiring six colors must use a
cone $C\in\mathcal A$ with $\col(C)=[5]$.
\end{lemma}
\begin{proof}
If each remaining cone of a completion misses a color, give that
color to the corresponding new vertex. Its neighbors all lie in
$B$, and the new vertices are independent. This extends $\col$
to the entire completion.
\end{proof}

In Algorithm~\ref{alg:extend}, let $\mathcal C$ contain all legal
cones of sizes $5$ through $D$. For any cone $C$ let $M(C)$ be the
set of cones in $\mathcal C$ that are compatible with $C$ and
incomparable with $C$ under inclusion. Fix an order $\prec$ on
$\mathcal C$. For a set $R$ of choices write
$R_{<C}=\{C'\in R:C'\prec C\}$. Algorithm~\ref{alg:cores} uses
the same notation with a different set of cones.

\begin{pseudocode}{alg:extend}{Independent extension of a five-chromatic base $B$}
\Require $B,q,D$ as in Table~\ref{tab:branches}. Start with
         $\Call{Extend}{\varnothing,\mathcal C}$.
\Ensure A graph that needs six colors, or \textsc{Exhausted}.
\Function{Extend}{$Q,\mathcal A$}
 \State Apply \textsc{Prune} to $(Q,\mathcal A)$ with $(m,d,D)=(q,5,D)$.
 \If{the node is rejected} \State \Return \textsc{Exhausted} \EndIf
 \State Find a proper five-coloring $\col$ of $B(Q)$ by exact search.
 \If{no coloring exists} \State \Return $B(Q)$ \EndIf
 \If{$|Q|=q$} \State \Return \textsc{Exhausted} \EndIf
 \State $R\gets\{C\in\mathcal A:\col(C)=[5]\}$
 \For{$C\in R$ in increasing order}
   \State $\mathcal A'\gets(\mathcal A\setminus R_{<C})\cap M(C)$
   \State $X\gets\Call{Extend}{Q\cup\{C\},\mathcal A'}$
   \If{$X\ne\textsc{Exhausted}$} \State \Return $X$ \EndIf
 \EndFor
 \State \Return \textsc{Exhausted}
\EndFunction
\end{pseudocode}

The coloring routine uses the saturation order of Br\'elaz~\cite{Brelaz1979}.
The saturation of an uncolored vertex is the number of distinct colors
on its colored neighbors. Choose a vertex of largest saturation, then
of largest degree, then of smallest label. Try every permissible color
already in use and, when possible, one unused color. The unused colors
are interchangeable. This explores every coloring up to renaming the
colors. If interrupted, the program resumes from a checkpoint
as described in Appendix~\ref{sec:restart}.

A coloring can exclude many graphs in a single step. Kirchweger,
Peitl, and Szeider~\cite{KPS2023} used this idea in a Boolean
satisfiability search for graphs of high chromatic number. Here
Lemma~\ref{lem:rainbow} turns a coloring into a set of choices for
the next neighborhood. In particular, an empty $R$ ends the branch
even when there are many available cones.

\begin{proposition}\label{prop:search}
Let $B$ be a five-chromatic $J_4$-free graph. If $B$ admits a
six-vertex-critical $J_4$-free extension by $q$ independent vertices
with independence number $q$ and maximum degree at most $D$,
Algorithm~\ref{alg:extend} finds a graph that needs six colors.
\end{proposition}
\begin{proof}
Fix such an extension. Its cones satisfy Lemmas~\ref{lem:delete},
\ref{lem:cones}, and~\ref{lem:hall}, so the pruning rules keep
every cone still needed along a branch leading to it. At a
five-colorable node, Lemma~\ref{lem:rainbow} gives a first remaining
cone $C$ of the extension in the ordered set $R$. All its other
remaining cones belong to $M(C)$ and none belongs to $R_{<C}$.
The child for $C$ therefore retains the extension. Repeating this
argument reaches a non-five-colorable graph after at most $q$
choices, unless the search has already found one. Every returned
graph is six-colorable by giving the added independent set a new
color.
\end{proof}

\section{Generating the five-chromatic bases}\label{sec:cores}

For bases of orders 16 and 17 we can use the catalogues directly.
An order-18 base either has a five-chromatic vertex deletion or
is five-vertex-critical. The first case calls for a one-vertex
extension. We treat the second by generating critical graphs from
four-chromatic parents.

\subsection{Critical graphs from four-colorings}

Let $A$ be a four-chromatic $J_4$-free graph. We seek a
five-vertex-critical graph $K$ obtained by adding $a$ independent
vertices to $A$, with $\alpha(K)=a$ and $\Delta(K)\le D$.
We call $K$ a \emph{critical core} when it is used as the base of
the final extension. By Lemma~\ref{lem:delete}, the new cones belong
to the set $\cones$ of all legal cones of sizes 4 through $D$.

A proper four-coloring $\col$ of $A$ determines a \emph{pattern}
$P_{\col}$. For $v\in V(A)$, a proper four-coloring $\psi$ of $A-v$
determines a \emph{deletion pattern} $P_{v,\psi}$. We set
\[
 P_{\col}=\{C\in\cones:\col(C)=[4]\},\qquad
 P_{v,\psi}=\{C\in\cones:\psi(C\setminus\{v\})=[4]\}.
\]
Each pattern is a set of original cones. Two cones that become
equal after deleting $v$ retain their separate identities. Permuting
the colors leaves a pattern unchanged, so we enumerate colorings
up to such permutations.

\begin{proposition}\label{prop:patterns}
Let $Q\subseteq\cones$ be a family of pairwise compatible cones.
Then $K=A(Q)$ is five-vertex-critical if and only if all three
conditions below hold.
\begin{enumerate}
\item $Q\cap P_{\col}\ne\varnothing$ for every proper four-coloring
      $\col$ of $A$.
\item For each $C\in Q$, some $\col$ satisfies $Q\cap P_{\col}=\{C\}$.
\item For each $v\in V(A)$, some proper four-coloring $\psi$ of
      $A-v$ satisfies $Q\cap P_{v,\psi}=\varnothing$.
\end{enumerate}
\end{proposition}
\begin{proof}
A four-coloring of $A$ extends to $K$ exactly when it has no rainbow
cone in $Q$. Condition 1 rules out all such extensions. A fifth color
always suffices for the new vertices, so condition 1 is equivalent to
$\chi(K)=5$.

With condition 1 in force, deleting the new vertex with cone $C$
allows a four-coloring exactly when $C$ is the only rainbow cone
of $Q$ for some coloring of $A$. This is condition 2. Deleting an
old vertex $v$ changes each cone to $C\setminus\{v\}$. A coloring
of $A-v$ extends precisely when no such cone is rainbow, giving
condition 3. Together the last two conditions test every vertex
deletion.
\end{proof}

The old-vertex test is essential. For example, start with a
five-vertex-critical extension and add an isolated vertex to its
parent, leaving all cones unchanged. The first two tests still
hold because every coloring of the original parent extends to the
isolated vertex. Deleting that vertex leaves the original
five-chromatic graph, so the third test fails.

Say that $Q$ \emph{hits} a pattern if their intersection is nonempty.
A \emph{private pattern} for $C\in Q$ meets $Q$ only in $C$.
Let $\mathcal P$ be the family of distinct inclusion-minimal patterns
$P_{\col}$, and let $\mathcal D_v$ be the corresponding family of
inclusion-minimal deletion patterns for a fixed $v$.

\begin{lemma}\label{lem:minpatterns}
Proposition~\ref{prop:patterns} remains valid when the three tests
use only $\mathcal P$ and the families $\mathcal D_v$.
\end{lemma}
\begin{proof}
Each pattern contains a minimal one. Hitting all minimal patterns
therefore gives condition 1. Once condition 1 holds, any minimal
pattern contained in a private pattern for $C$ is itself private
for $C$. Finally, a deletion pattern disjoint from $Q$ contains
a minimal one disjoint from $Q$ in the same family. The reverse
implications follow because each retained pattern comes from a
coloring.
\end{proof}

\subsection{Searching for a cover by cones}

As $Q$ grows, a selected cone can lose its last private pattern,
and an old vertex can lose its last unhit deletion pattern. Neither
loss can be reversed by adding cones. These tests let us stop a branch
before we have chosen all $a$ cones. If every pattern is already hit
while $|Q|<a$, any extra cone would lack a private pattern.

\begin{pseudocode}{alg:cores}{Generate critical extensions of a four-chromatic graph $A$}
\Require $A,a,D,\cones,\mathcal P$ and the families $\mathcal D_v$.
 Start with $\Call{Cover}{\varnothing,\cones}$.
\Ensure Output all required five-vertex-critical extensions of $A$.
\Procedure{Cover}{$Q,\mathcal A$}
 \State Apply \textsc{Prune} to $(Q,\mathcal A)$ with $(m,d,D)=(a,4,D)$.
 \If{the node is rejected} \State \Return \EndIf
 \If{some $C\in Q$ has no private pattern in $\mathcal P$} \State \Return \EndIf
 \If{some $v\in V(A)$ has every pattern in $\mathcal D_v$ hit by $Q$} \State \Return \EndIf
 \State $\mathcal U\gets\{P\in\mathcal P:P\cap Q=\varnothing\}$
 \If{$|Q|=a$}
   \If{$\mathcal U=\varnothing$} \State Output $A(Q)$. \EndIf
   \State \Return
 \EndIf
 \If{$\mathcal U=\varnothing$ or $|\mathcal U|>(a-|Q|)\,b(\mathcal A,\mathcal U)$}
    \State \Return
 \EndIf
 \State Choose $P\in\mathcal U$ and set $R\gets P\cap\mathcal A$.
 \For{$C\in R$ in increasing order}
   \State $\mathcal A'\gets(\mathcal A\setminus R_{<C})\cap M(C)$
   \State $\Call{Cover}{Q\cup\{C\},\mathcal A'}$
 \EndFor
\EndProcedure
\end{pseudocode}

Here $\mathcal U$ contains the patterns still to be hit and
\[
 b(\mathcal A,\mathcal U)=
 \max_{C\in\mathcal A}|\{P\in\mathcal U:C\in P\}|,
\]
with value zero when $\mathcal A$ is empty. The remaining $a-|Q|$
cones can hit at most $(a-|Q|)b(\mathcal A,\mathcal U)$ patterns.
Every completion must select a cone in $R$ for the chosen unhit
pattern. The first such cone determines its branch, exactly as in
Algorithm~\ref{alg:extend}. At a leaf, the three pattern tests and
\textsc{Prune} verify criticality, degrees, and independence number.
This proves completeness. A private pattern of a final selection
is private for its cone from the moment we select it.

\subsection{The six families at order 24}

A catalogue lists graphs up to isomorphism. We apply each branch's
bounds when reading the entries.

\begin{computation}\label{comp:bases}
The catalogues cover the required $J_4$-free graphs. They list
299 and 83,239 five-chromatic graphs of orders 16 and 17, respectively,
130,486 four-chromatic graphs of order 12, and 281,105
four-vertex-critical graphs of order 13 in the range specified below.
\end{computation}
Appendix~\ref{sec:prep} gives the verification procedure.
The order-12 count also agrees with the enumeration of
Hassan et al.~\cite{Hassan2023}. A catalogue entry used to start
one task is called a \emph{seed}. Table~\ref{tab:tasks} groups
the tasks by the way they produce a base for Algorithm~\ref{alg:extend}.

\begin{table}[htbp]
\centering\small
\caption{The six families at order 24. Each task starts from one seed
and adds $q$ independent vertices to each resulting base.}
\label{tab:tasks}
\begin{tabular}{@{}cr>{\raggedright\arraybackslash}p{.64\linewidth}c@{}}
\toprule
Family & Seeds & Construction of the five-chromatic base & $q$\\
\midrule
A & 299 & Use the order-16 seed directly. & 8\\
B & 83,239 & Use the order-17 seed directly. & 7\\
C & 83,239 & Extend an order-17 seed by one vertex to a noncritical base. & 6\\
D & 130,486 & Add six independent vertices to an order-12 parent to form a critical core. & 6\\
E & 130,486 & Extend an order-12 seed to a noncritical order-13 parent,
then add five independent vertices to form a critical core. & 6\\
F & 281,105 & Add five independent vertices to a critical order-13 parent
to form a critical core. & 6\\
\midrule
Total & 708,854 & &\\
\bottomrule
\end{tabular}
\end{table}

Families A and B use both critical and noncritical bases. It remains
to cover every order-18 base $B$ with $\chi(B)=5$, $\alpha(B)\le6$,
and $\Delta(B)\le10$. A noncritical $B$ has a five-chromatic
vertex deletion, which places it in family C. For a critical $B$,
\eqref{eq:ramsey} gives $5\le a=\alpha(B)\le6$. Deleting a maximum
independent set leaves a four-chromatic parent $A$.

If $a=6$, then $n(A)=12$ and family D applies.
If $a=5$, then $n(A)=13$ and Lemma~\ref{lem:degree} gives
$\Delta(A)\le\Delta(B)\le8$. A noncritical $A$ has a
four-chromatic vertex deletion and belongs to family E.
A critical $A$ satisfies $4\le\alpha(A)\le5$ by \eqref{eq:ramsey}
and inclusion in $B$. It belongs to family F. Its own maximum
independent set leaves a three-chromatic graph of order 9 or 8.
This explains the range of the order-13 catalogue.

In families E and F, Algorithm~\ref{alg:cores} uses $(a,D)=(5,8)$.
In family D it uses $(6,10)$. All three families then apply
Algorithm~\ref{alg:extend} with $(q,D)=(6,10)$. The distinction
between the two stages matters because the final six vertices can
increase the degrees of the core vertices.

\subsection{Choosing the parent of a noncritical graph}\label{sec:canon}

Noncritical extensions occur in families C and E. In both families
we try every legal cone, including the empty one, subject to the
inherited upper bounds. The new graph retains the parent's
chromatic number $k$. For C this follows from \eqref{eq:oldbounds},
and for E from $F_v(2^4;J_4)=15$.

A canonical form assigns the same labeled graph to all isomorphic
copies of a graph. An automorphism is an adjacency-preserving
permutation of the vertices. The orbit of a vertex consists of
its images under all automorphisms. Kirchweger and Szeider~\cite{KS2024}
compare partially generated graphs in lexicographic order to remove
isomorphic copies. For a one-vertex extension we can instead choose
a deletion orbit in the completed graph. Following McKay's canonical
construction path method~\cite{McKay1998}, we use
\texttt{nauty}~\cite{McKayPiperno2014} to compute a canonical
labeling and the vertex orbits of each extension $H$.
In canonical order, take the first vertex whose deletion leaves
chromatic number $k$. Accept $H$ when its new vertex belongs to
the orbit of this chosen vertex.

\begin{lemma}\label{lem:orbit}
The orbit rule accepts a representation of every required noncritical
extension in families C and E.
\end{lemma}
\begin{proof}
Two labelings that put $H$ in canonical form differ by an
automorphism of $H$. The selected orbit is therefore independent
of the original labels. Delete a vertex in this orbit. The parent
retains chromatic number $k$ and inherits the upper bounds on
degree and independence number. By Computational
result~\ref{comp:bases} an isomorphic parent occurs in the
catalogue. Transporting the deleted vertex's neighborhood to that
copy restores $H$ with the new vertex in the chosen orbit.
\end{proof}

The orbit test allows symmetric vertices to exchange roles.
Appendix~\ref{sec:audit} reports a direct comparison with a test
that accepts a single vertex label.

\section{Computational results}\label{sec:computation}

\subsection{Orders 22 and 23}

\begin{computation}\label{comp:small}
Every $J_4$-free graph of order 22 or 23 is five-colorable.
\end{computation}

We searched the first three rows of Table~\ref{tab:branches} in
increasing order of $n(G)$. At order 22, the lower bound
in \eqref{eq:oldbounds} makes any counterexample a smallest one.
There is just one possible pair $(n(B),q)=(16,6)$.
Algorithm~\ref{alg:extend} exhausted this branch without a candidate.
With order 22 excluded, the same argument at order 23 gives the
pairs $(17,6)$ and $(16,7)$. Neither search returned a candidate.
Computational result~\ref{comp:bases} covers the bases in these
three rows, and Proposition~\ref{prop:search} proves that a
counterexample would have been found. Appendix~\ref{sec:smaller}
gives the input files and search parameters.

\subsection{The six families at order 24}

For each seed in Table~\ref{tab:tasks}, the program searches the
base directly or generates intermediate graphs one at a time.
It applies Algorithm~\ref{alg:extend} to each resulting base before
requesting the next one. The task ends when the generator and all
of its extension searches have finished. A \emph{candidate} is any
partial or completed extension for which the exact coloring search
rules out five colors.

\begin{table}[htbp]
\centering\small
\caption{Results of the six families in Table~\ref{tab:tasks}.
The last three columns count operations and outcomes of the final
extension search.}
\label{tab:results}
\setlength{\tabcolsep}{3pt}
\begin{tabular}{@{}crrrr@{}}
\toprule
Family & \shortstack[r]{Exhausted\\tasks} & \shortstack[r]{Extension\\nodes} & \shortstack[r]{Coloring\\calls} & Candidates\\
\midrule
A & 299     & 2,317,006      & 2,312,580      & 0\\
B & 83,239  & 13,736,940,050 & 11,607,069,224 & 0\\
C & 83,239  & 11,625,475,831 & 1,739,664,098  & 0\\
D & 130,486 & 207,481,556    & 34,032,918     & 0\\
E & 130,486 & 50,423,135     & 11,651,631     & 0\\
F & 281,105 & 93,738         & 21,522         & 0\\
\midrule
Total & 708,854 & 25,622,731,316 & 13,394,751,973 & 0\\
\bottomrule
\end{tabular}
\end{table}

The final extension searches visited 25,622,731,316 nodes.
Their 13,394,751,973 coloring calls visited a total of
319,805,401,989 nodes in the coloring search trees.
The 32 single-threaded workers finished in 4 hours, 18 minutes,
and 14 seconds of wall time. Appendix~\ref{sec:audit} gives the
per-family counts and elapsed times.

\subsection{Coverage of the search}

The checks needed for a computer-assisted proof depend on how the
search is organized. Angeltveit and McKay~\cite{Angeltveit2026}
combined linear programming and case enumeration to prove
$R(K_5,K_5)\le46$. Li et al.~\cite{Li2025} combined Boolean
satisfiability and computer algebra to certify the values of
$R(K_3,K_8)$ and $R(K_3,K_9)$. Here the generation proofs show
that the seeds cover all possible bases. We check completion
against the list of seeds.

We matched the records from all 32 workers to the fixed list of
708,854 task identifiers. Each identifier occurred exactly once
with a valid record of exhaustion. No worker reported a candidate.
Appendix~\ref{sec:audit} describes the checks on the records.

\begin{proposition}\label{prop:exclusion}
Every $J_4$-free graph of order 24 is five-colorable.
\end{proposition}
\begin{proof}
By \eqref{eq:oldbounds} and Computational result~\ref{comp:small},
an order-24 counterexample would be a smallest one.
Proposition~\ref{prop:24} leaves three possible base orders.
The catalogues in Computational result~\ref{comp:bases} cover the
bases of orders 16 and 17 in families A and B. For order 18,
Lemma~\ref{lem:orbit} covers the noncritical bases in family C
and the noncritical parents in family E. Algorithm~\ref{alg:cores}
then covers all critical bases in families D, E, and F by
Proposition~\ref{prop:patterns} and Lemma~\ref{lem:minpatterns}.
For the base of any counterexample,
Proposition~\ref{prop:search} would force a candidate. All six
families were exhausted without one.
\end{proof}

\section{A direct check of the known upper bound}\label{sec:witness}

\subsection{Four binary coordinates}

\begin{figure}[!htb]
\centering
\definecolor{fwcenter}{HTML}{B58A54}
\definecolor{fwsigned}{HTML}{407C75}
\definecolor{fwbinary}{HTML}{2D4E69}
\definecolor{fwincidence}{HTML}{B0BFC1}
\definecolor{fwclebsch}{HTML}{748696}
\definecolor{fwinner}{HTML}{688C87}
\definecolor{fwcentral}{HTML}{A49170}
\resizebox{0.78\linewidth}{!}{%
\begin{tikzpicture}[x=1.55cm,y=1.55cm,line cap=round,line join=round,
  gv/.style={circle,draw=white,line width=0.32pt,inner sep=0pt},
  center/.style={fill=fwcenter,minimum size=2.3mm},
  signed/.style={fill=fwsigned,minimum size=2.1mm},
  binary/.style={fill=fwbinary,minimum size=1.9mm},
  inc/.style={draw=fwincidence,line width=0.38pt},
  cleb/.style={draw=fwclebsch,line width=0.46pt},
  matching/.style={draw=fwinner,line width=0.48pt},
  spoke/.style={draw=fwcentral,line width=0.48pt}]
  \coordinate (p0) at (0.000000,0.000000);
  \coordinate (p1) at (3.800000,3.800000);
  \coordinate (p2) at (-1.600000,3.800000);
  \coordinate (p3) at (3.800000,-1.600000);
  \coordinate (p4) at (1.600000,3.800000);
  \coordinate (p5) at (3.800000,1.600000);
  \coordinate (p6) at (-3.800000,-3.800000);
  \coordinate (p7) at (1.600000,-3.800000);
  \coordinate (p8) at (-3.800000,1.600000);
  \coordinate (p9) at (-1.600000,-3.800000);
  \coordinate (p10) at (-3.800000,-1.600000);
  \coordinate (p11) at (-1.600000,-1.600000);
  \coordinate (p12) at (-3.800000,3.800000);
  \coordinate (p13) at (-1.600000,1.600000);
  \coordinate (p14) at (1.600000,-1.600000);
  \coordinate (p15) at (3.800000,-3.800000);
  \coordinate (p16) at (1.600000,1.600000);
  \coordinate (p17) at (1.120000,0.000000);
  \coordinate (p18) at (0.000000,1.120000);
  \coordinate (p19) at (0.800000,0.800000);
  \coordinate (p20) at (-0.800000,0.800000);
  \coordinate (p21) at (0.800000,-0.800000);
  \coordinate (p22) at (-0.800000,-0.800000);
  \coordinate (p23) at (0.000000,-1.120000);
  \coordinate (p24) at (-1.120000,0.000000);
  \draw[inc] (p1) -- (p17);
  \draw[inc] (p1) -- (p18);
  \draw[inc] (p1) .. controls (3.106413,2.493587) and (2.106413,1.493587) .. (p19);
  \draw[inc] (p1) .. controls (2.164697,2.956354) and (0.631363,1.956354) .. (p20);
  \draw[inc] (p2) .. controls (-1.398067,2.028892) and (-0.491401,0.762225) .. (p17);
  \draw[inc] (p2) .. controls (-0.894569,2.217326) and (-0.094569,0.683993) .. (p21);
  \draw[inc] (p2) .. controls (-0.479483,2.415162) and (-0.212816,0.881829) .. (p22);
  \draw[inc] (p2) .. controls (-0.965229,2.192988) and (-0.431896,0.552988) .. (p23);
  \draw[inc] (p3) .. controls (2.028892,-1.398067) and (0.762225,-0.491401) .. (p18);
  \draw[inc] (p3) -- (p21);
  \draw[inc] (p3) .. controls (2.415162,-0.479483) and (0.881829,-0.212816) .. (p22);
  \draw[inc] (p3) .. controls (2.192988,-0.965229) and (0.552988,-0.431896) .. (p24);
  \draw[inc] (p4) -- (p19);
  \draw[inc] (p4) .. controls (0.479483,2.415162) and (0.212816,0.881829) .. (p21);
  \draw[inc] (p4) .. controls (0.965229,2.192988) and (0.431896,0.552988) .. (p23);
  \draw[inc] (p4) .. controls (1.398067,2.028892) and (0.491401,0.762225) .. (p24);
  \draw[inc] (p5) .. controls (2.415162,0.479483) and (0.881829,0.212816) .. (p20);
  \draw[inc] (p5) .. controls (2.217326,0.894569) and (0.683993,0.094569) .. (p22);
  \draw[inc] (p5) .. controls (2.028892,1.398067) and (0.762225,0.491401) .. (p23);
  \draw[inc] (p5) .. controls (2.192988,0.965229) and (0.552988,0.431896) .. (p24);
  \draw[inc] (p6) .. controls (-2.164697,-2.956354) and (-0.631363,-1.956354) .. (p21);
  \draw[inc] (p6) .. controls (-3.106413,-2.493587) and (-2.106413,-1.493587) .. (p22);
  \draw[inc] (p6) -- (p23);
  \draw[inc] (p6) -- (p24);
  \draw[inc] (p7) .. controls (0.965229,-2.192988) and (0.431896,-0.552988) .. (p18);
  \draw[inc] (p7) .. controls (0.479483,-2.415162) and (0.212816,-0.881829) .. (p19);
  \draw[inc] (p7) .. controls (0.894569,-2.217326) and (0.094569,-0.683993) .. (p20);
  \draw[inc] (p7) .. controls (1.398067,-2.028892) and (0.491401,-0.762225) .. (p24);
  \draw[inc] (p8) .. controls (-2.192988,0.965229) and (-0.552988,0.431896) .. (p17);
  \draw[inc] (p8) .. controls (-2.415162,0.479483) and (-0.881829,0.212816) .. (p19);
  \draw[inc] (p8) -- (p20);
  \draw[inc] (p8) .. controls (-2.028892,1.398067) and (-0.762225,0.491401) .. (p23);
  \draw[inc] (p9) .. controls (-1.398067,-2.028892) and (-0.491401,-0.762225) .. (p17);
  \draw[inc] (p9) .. controls (-0.965229,-2.192988) and (-0.431896,-0.552988) .. (p18);
  \draw[inc] (p9) .. controls (-0.479483,-2.415162) and (-0.212816,-0.881829) .. (p20);
  \draw[inc] (p9) -- (p22);
  \draw[inc] (p10) .. controls (-2.192988,-0.965229) and (-0.552988,-0.431896) .. (p17);
  \draw[inc] (p10) .. controls (-2.028892,-1.398067) and (-0.762225,-0.491401) .. (p18);
  \draw[inc] (p10) .. controls (-2.217326,-0.894569) and (-0.683993,-0.094569) .. (p19);
  \draw[inc] (p10) .. controls (-2.415162,-0.479483) and (-0.881829,-0.212816) .. (p21);
  \draw[inc] (p11) .. controls (-1.106413,-0.493587) and (-0.306413,0.306413) .. (p19);
  \draw[inc] (p11) .. controls (-1.055053,-0.892760) and (-0.788386,-0.092760) .. (p20);
  \draw[inc] (p11) -- (p23);
  \draw[inc] (p11) -- (p24);
  \draw[inc] (p12) -- (p18);
  \draw[inc] (p12) .. controls (-2.493587,3.106413) and (-1.493587,2.106413) .. (p20);
  \draw[inc] (p12) .. controls (-2.956354,2.164697) and (-1.956354,0.631363) .. (p22);
  \draw[inc] (p12) -- (p24);
  \draw[inc] (p13) -- (p18);
  \draw[inc] (p13) .. controls (-0.892760,1.055053) and (-0.092760,0.788386) .. (p19);
  \draw[inc] (p13) .. controls (-0.493587,1.106413) and (0.306413,0.306413) .. (p21);
  \draw[inc] (p13) -- (p24);
  \draw[inc] (p14) -- (p17);
  \draw[inc] (p14) .. controls (0.493587,-1.106413) and (-0.306413,-0.306413) .. (p20);
  \draw[inc] (p14) .. controls (0.892760,-1.055053) and (0.092760,-0.788386) .. (p22);
  \draw[inc] (p14) -- (p23);
  \draw[inc] (p15) -- (p17);
  \draw[inc] (p15) .. controls (2.956354,-2.164697) and (1.956354,-0.631363) .. (p19);
  \draw[inc] (p15) .. controls (2.493587,-3.106413) and (1.493587,-2.106413) .. (p21);
  \draw[inc] (p15) -- (p23);
  \draw[inc] (p16) -- (p17);
  \draw[inc] (p16) -- (p18);
  \draw[inc] (p16) .. controls (1.055053,0.892760) and (0.788386,0.092760) .. (p21);
  \draw[inc] (p16) .. controls (1.106413,0.493587) and (0.306413,-0.306413) .. (p22);
  \draw[cleb] (p1) .. controls (2.000000,3.366667) and (0.200000,3.366667) .. (p2);
  \draw[cleb] (p1) .. controls (4.233333,2.000000) and (4.233333,0.200000) .. (p3);
  \draw[cleb] (p1) -- (p4);
  \draw[cleb] (p1) -- (p5);
  \draw[cleb] (p1) .. controls (1.573080,0.960254) and (-0.960254,-1.573080) .. (p6);
  \draw[cleb] (p2) .. controls (-0.262987,1.380497) and (0.803680,-1.152837) .. (p7);
  \draw[cleb] (p2) .. controls (-2.033333,2.000000) and (-2.033333,0.200000) .. (p11);
  \draw[cleb] (p2) -- (p12);
  \draw[cleb] (p2) -- (p13);
  \draw[cleb] (p3) .. controls (1.152837,-0.803680) and (-1.380497,0.262987) .. (p8);
  \draw[cleb] (p3) .. controls (2.000000,-2.033333) and (0.200000,-2.033333) .. (p11);
  \draw[cleb] (p3) -- (p14);
  \draw[cleb] (p3) -- (p15);
  \draw[cleb] (p4) .. controls (0.803680,1.152837) and (-0.262987,-1.380497) .. (p9);
  \draw[cleb] (p4) .. controls (-0.200000,3.366667) and (-2.000000,3.366667) .. (p12);
  \draw[cleb] (p4) .. controls (2.033333,2.000000) and (2.033333,0.200000) .. (p14);
  \draw[cleb] (p4) -- (p16);
  \draw[cleb] (p5) .. controls (1.380497,0.262987) and (-1.152837,-0.803680) .. (p10);
  \draw[cleb] (p5) .. controls (2.000000,2.033333) and (0.200000,2.033333) .. (p13);
  \draw[cleb] (p5) .. controls (4.233333,-0.200000) and (4.233333,-2.000000) .. (p15);
  \draw[cleb] (p5) -- (p16);
  \draw[cleb] (p6) .. controls (-2.000000,-3.366667) and (-0.200000,-3.366667) .. (p7);
  \draw[cleb] (p6) .. controls (-4.233333,-2.000000) and (-4.233333,-0.200000) .. (p8);
  \draw[cleb] (p6) -- (p9);
  \draw[cleb] (p6) -- (p10);
  \draw[cleb] (p7) -- (p14);
  \draw[cleb] (p7) -- (p15);
  \draw[cleb] (p7) .. controls (2.033333,-2.000000) and (2.033333,-0.200000) .. (p16);
  \draw[cleb] (p8) -- (p12);
  \draw[cleb] (p8) -- (p13);
  \draw[cleb] (p8) .. controls (-2.000000,2.033333) and (-0.200000,2.033333) .. (p16);
  \draw[cleb] (p9) -- (p11);
  \draw[cleb] (p9) .. controls (-2.033333,-2.000000) and (-2.033333,-0.200000) .. (p13);
  \draw[cleb] (p9) .. controls (0.200000,-3.366667) and (2.000000,-3.366667) .. (p15);
  \draw[cleb] (p10) -- (p11);
  \draw[cleb] (p10) .. controls (-4.233333,0.200000) and (-4.233333,2.000000) .. (p12);
  \draw[cleb] (p10) .. controls (-2.000000,-2.033333) and (-0.200000,-2.033333) .. (p14);
  \draw[cleb] (p11) .. controls (-0.839746,-0.226920) and (0.226920,0.839746) .. (p16);
  \draw[cleb] (p12) .. controls (-0.960254,1.573080) and (1.573080,-0.960254) .. (p15);
  \draw[cleb] (p13) .. controls (-0.226920,0.839746) and (0.839746,-0.226920) .. (p14);
  \draw[matching] (p17) .. controls (0.373333,-0.293333) and (-0.373333,-0.293333) .. (p24);
  \draw[matching] (p18) .. controls (0.293333,0.373333) and (0.293333,-0.373333) .. (p23);
  \draw[matching] (p19) .. controls (0.474085,0.059249) and (-0.059249,-0.474085) .. (p22);
  \draw[matching] (p20) .. controls (-0.059249,0.474085) and (0.474085,-0.059249) .. (p21);
  \draw[spoke] (p0) -- (p17);
  \draw[spoke] (p0) -- (p18);
  \draw[spoke] (p0) -- (p19);
  \draw[spoke] (p0) -- (p20);
  \draw[spoke] (p0) -- (p21);
  \draw[spoke] (p0) -- (p22);
  \draw[spoke] (p0) -- (p23);
  \draw[spoke] (p0) -- (p24);
  \node[gv,center] at (p0) {};
  \node[gv,binary] at (p1) {};
  \node[gv,binary] at (p2) {};
  \node[gv,binary] at (p3) {};
  \node[gv,binary] at (p4) {};
  \node[gv,binary] at (p5) {};
  \node[gv,binary] at (p6) {};
  \node[gv,binary] at (p7) {};
  \node[gv,binary] at (p8) {};
  \node[gv,binary] at (p9) {};
  \node[gv,binary] at (p10) {};
  \node[gv,binary] at (p11) {};
  \node[gv,binary] at (p12) {};
  \node[gv,binary] at (p13) {};
  \node[gv,binary] at (p14) {};
  \node[gv,binary] at (p15) {};
  \node[gv,binary] at (p16) {};
  \node[gv,signed] at (p17) {};
  \node[gv,signed] at (p18) {};
  \node[gv,signed] at (p19) {};
  \node[gv,signed] at (p20) {};
  \node[gv,signed] at (p21) {};
  \node[gv,signed] at (p22) {};
  \node[gv,signed] at (p23) {};
  \node[gv,signed] at (p24) {};
\end{tikzpicture}%
}

\caption{The 25-vertex graph $W$ studied by Goedgebeur et al.%
~\cite{GHJM2023} and used by Hassan et al.~\cite{Hassan2023} for
the upper bound. We draw its 116 edges from the published data
to show a quarter-turn symmetry. Bronze, teal, and navy mark the
orbits of the center, coordinate vertices, and binary vertices,
respectively.}
\label{fig:witness}
\end{figure}
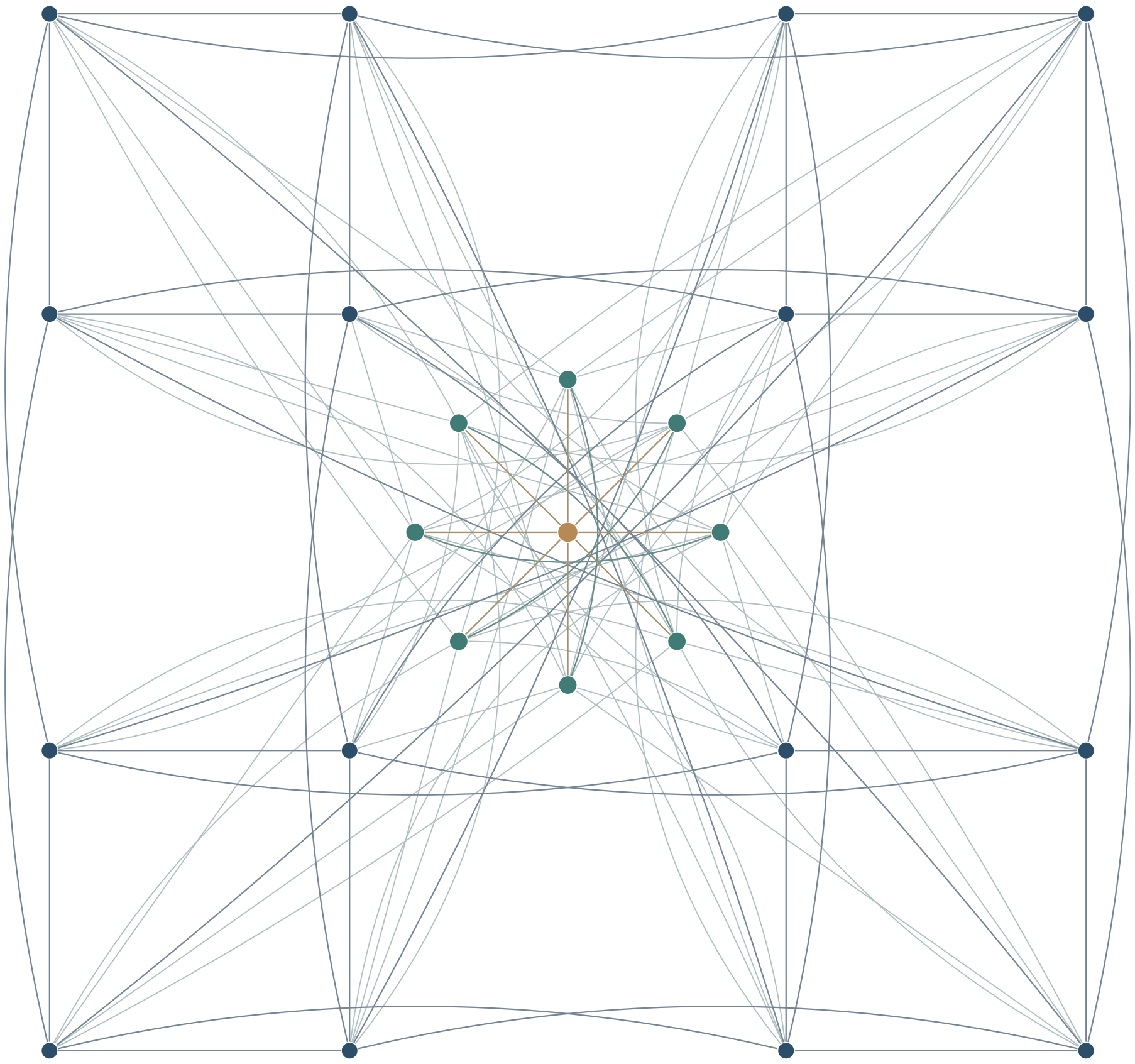

Let $W$ be the 25-vertex graph used by Hassan et al.~\cite{Hassan2023}
to prove $F_v(2^5;J_4)\le25$. The following coordinates make its
symmetries explicit and shorten the coloring test. Its vertex set is
\[
 \{c\}\ \cup\ \{p_i^\varepsilon:i\in[4],\ \varepsilon\in\{0,1\}\}
 \ \cup\ \{x_b:b\in\{0,1\}^4\}.
\]
We call $c$ the center, the $p_i^\varepsilon$ the coordinate vertices,
and the $x_b$ the binary vertices. For $b=(b_1,b_2,b_3,b_4)$ and
$b'\in\{0,1\}^4$, the Hamming distance $d_H(b,b')$ is the number of
coordinates in which the vectors differ. The edges of $W$ are
\begin{enumerate}
\item $cp_i^\varepsilon$ for every $i$ and $\varepsilon$,
\item $p_i^0p_i^1$ for every $i$,
\item $p_i^{b_i}x_b$ for every $i$ and $b$,
\item $x_bx_{b'}$ for $d_H(b,b')\in\{3,4\}$.
\end{enumerate}
Each binary vertex has four binary neighbors at distance three and
one at distance four. The four edge classes have sizes $8$, $4$,
$64$, and $16\cdot5/2=40$, respectively. We obtain
\begin{equation}\label{eq:wparams}
 n(W)=25,\qquad e(W)=116,\qquad
 \dd(c)=8,\quad \dd(p_i^\varepsilon)=10,\quad \dd(x_b)=9.
\end{equation}
Figure~\ref{fig:witness} shows the three degree classes.
Appendix~\ref{sec:draw} identifies these vertices with the entries
in the published graph6 record \file{thm5.g6}~\cite{Hassan2023}.

Write $C_2$ for the cyclic group of order two, $C_2^4$ for its
fourfold direct product, and $S_4$ for the permutations of the four
coordinates. In the semidirect product below, $S_4$ permutes the four factors of $C_2^4$.

\begin{proposition}\label{prop:aut}
The automorphism group of $W$ is $C_2^4\rtimes S_4$, of order 384.
Its vertex orbits have sizes $1$, $8$, and $16$.
\end{proposition}
\begin{proof}
Permuting the coordinates and independently flipping bits preserves
all four edge classes, giving $2^4\cdot4!=384$ automorphisms.
Every automorphism fixes $c$ and preserves the coordinate vertices
by degree. It can only permute their four edges and swap endpoints.
The four coordinate neighbors of $x_b$ then determine its image.
The group acts transitively on each degree class.
\end{proof}

\subsection{Common neighbors and triangles}

\begin{proposition}\label{prop:wfree}
The graph $W$ is $J_4$-free and has 36 triangles.
\end{proposition}
\begin{proof}
We check the four edge classes using Lemma~\ref{lem:local}.
The edge $cp_i^\varepsilon$ has the unique common neighbor
$p_i^{1-\varepsilon}$. The ends of $p_i^0p_i^1$ have only $c$ in
common, since a binary vertex meets exactly one of these two ends.

For $p_i^{b_i}x_b$ the only possible common neighbors are binary
vertices $x_{b'}$ with $b_i'=b_i$ and $d_H(b,b')\ge3$. Flipping
the other three bits gives exactly one such vertex.

For a binary edge $x_bx_{b'}$, write $h=d_H(b,b')$. The endpoints
have $4-h$ common coordinate neighbors. For any binary vector $t$,
each position where $b$ and $b'$ differ contributes one to
$d_H(b,t)+d_H(b',t)$, and each position where they agree contributes
at most two. Therefore
\[
 d_H(b,t)+d_H(b',t)\le h+2(4-h)=8-h\le5.
\]
A common binary neighbor would require a sum of at least six.
Every edge now has at most one common neighbor, proving
$J_4$-freeness.

The four edges $p_i^0p_i^1$ give four triangles through $c$.
Each of the $16\cdot4/2=32$ binary edges of distance three gives
one further triangle, and edges of distance four give none.
These account for every triangle, for a total of 36.
\end{proof}

\subsection{Six colors suffice and five do not}

An explicit proper six-coloring is given by
\begin{equation}\label{eq:sixcolor}
 \col(c)=1,\qquad
 \col(p_i^0)=5,\qquad \col(p_i^1)=6,\qquad
 \col(x_b)=1+2b_1+b_2.
\end{equation}
Two binary vectors with the same color agree in their first two
coordinates, so their Hamming distance is at most two and they
are nonadjacent. The other edge classes also join distinct
colors. This proves $\chi(W)\le6$.

To test whether five colors suffice, label the colors $0,1,2,3,4$
and give $c$ color 0. Each pair $p_i^0,p_i^1$ receives two
different colors from $[4]$. By Proposition~\ref{prop:aut}, we may
exchange the two ends of each pair and permute the four pairs.
The possible assignments therefore correspond to multisets of four
pairs chosen from $12,13,14,23,24,34$, where $ij$ denotes $\{i,j\}$.
There are $\binom{6+4-1}{4}=126$ such multisets. Permuting the four
nonzero colors reduces them to the eleven rows of
Table~\ref{tab:listcases}. To obtain the representative of a row,
sort the colors within each pair, sort the four pairs, and take the
lexicographically first result over all $4!$ permutations.

Write $u_i^0<u_i^1$ for the colors assigned to $p_i^0,p_i^1$ in a
representative. The colors still available to $x_b$ form the list
\begin{equation}\label{eq:lists}
 L(b)=\{0,1,2,3,4\}\setminus\{u_i^{b_i}:i\in[4]\}.
\end{equation}
A \emph{list coloring} is a proper coloring that assigns each vertex
a color from its list. The assignment extends to $W$ exactly when
the binary subgraph admits a list coloring. Its neighborhood at $b$
is $N_*(b)=\{t\in\{0,1\}^4:d_H(b,t)\ge3\}$. We break ties using
$j(b)=b_1+2b_2+4b_3+8b_4$.

\begin{pseudocode}{alg:lists}{Test a list assignment on the binary vertices}
\Require Uncolored vectors $U$ and their lists $L$. Initially
$U=\{0,1\}^4$ and $L$ is given by \eqref{eq:lists}.
\Ensure \textsc{True} exactly when the remaining lists admit a proper coloring.
\Function{Color}{$U,L$}
 \If{$U=\varnothing$} \State \Return \textsc{True} \EndIf
 \State Choose $b\in U$ minimizing $(|L(b)|,-|N_*(b)\cap U|,j(b))$ lexicographically.
 \State $U'\gets U\setminus\{b\}$
 \For{$z\in L(b)$ in increasing order}
   \State Copy the lists on $U'$ to $L'$.
   \For{$t\in N_*(b)\cap U'$}
     \State $L'(t)\gets L'(t)\setminus\{z\}$
   \EndFor
   \If{every list in $L'$ is nonempty}
     \If{$\Call{Color}{U',L'}$} \State \Return \textsc{True} \EndIf
   \EndIf
 \EndFor
 \State \Return \textsc{False}
\EndFunction
\end{pseudocode}

Choosing a shortest list first limits the number of branches.
Trying a color removes it from exactly the uncolored neighbors.
An empty list rules out that choice. Every other choice is tested
recursively on one fewer vertex, so induction on $|U|$ proves
the algorithm correct.

\newpage
\begin{table}[htbp]
\centering
\caption{List-coloring tests for $W$. The orbit size counts distinct
multisets under color permutations. The call count includes the initial
call to Algorithm~\ref{alg:lists}.}
\label{tab:listcases}
\begin{tabular}{clrrc}
\toprule
Type & Four color pairs & Orbit size & Recursive calls & List-colorable\\
\midrule
1  & $12,12,12,12$ & 6  & 124 & No\\
2  & $12,12,12,13$ & 24 & 13  & No\\
3  & $12,12,12,34$ & 6  & 16  & No\\
4  & $12,12,13,13$ & 12 & 7   & No\\
5  & $12,12,13,14$ & 12 & 5   & No\\
6  & $12,12,13,23$ & 12 & 7   & No\\
7  & $12,12,13,24$ & 12 & 5   & No\\
8  & $12,12,13,34$ & 24 & 3   & No\\
9  & $12,12,34,34$ & 3  & 1   & No\\
10 & $12,13,14,23$ & 12 & 1   & No\\
11 & $12,13,24,34$ & 3  & 1   & No\\
\midrule
Total & & 126 & 183 &\\
\bottomrule
\end{tabular}
\end{table}

All eleven searches returned \textsc{False} in a total of 183 calls.
A second implementation tested all 126 multisets. It recomputed
each list from the colored neighbors at every call and broke ties
between shortest lists by the smallest $j(b)$. It detected empty
lists on entry to the recursive call. This search also rejected
every multiset, in 2,131 calls.

\begin{proposition}[Hassan et al.~{\cite{Hassan2023}}]\label{prop:witness}
The graph $W$ is $J_4$-free, has order 25, and satisfies $\chi(W)=6$.
In particular, $F_v(2^5;J_4)\le25$.
\end{proposition}
\begin{proof}
Proposition~\ref{prop:wfree} proves $J_4$-freeness.
Equation~\eqref{eq:sixcolor} gives a six-coloring.
Any five-coloring would give one of the residual list colorings
in Table~\ref{tab:listcases}, all of which are excluded by the
search in Algorithm~\ref{alg:lists}. We obtain $\chi(W)=6$, and \eqref{eq:arrow}
gives the Folkman upper bound.
\end{proof}

\section{Determination of the Folkman number}\label{sec:main}

\begin{theorem}\label{thm:main}
The least order of a six-chromatic $J_4$-free graph is $25$. Equivalently,
\[
                  F_v(2^5;K_4-e)=25.
\]
\end{theorem}
\begin{proof}
The lower bound in \eqref{eq:oldbounds} excludes all orders up to 21.
Computational result~\ref{comp:small} excludes orders 22 and 23,
and Proposition~\ref{prop:exclusion} excludes order 24. This proves
$F_v(2^5;J_4)\ge25$. The upper bound of Hassan et al.~\cite{Hassan2023},
verified again in Proposition~\ref{prop:witness}, gives equality.
\end{proof}

\subsection*{Data and code availability}
The source code, input catalogues, order-24 results, and verification
tools are available on Zenodo at
\url{https://doi.org/10.5281/zenodo.23445033}.

\subsection*{Use of artificial intelligence}
The authors used AI tools to write code, check the mathematical
proofs, and draw Figure~\ref{fig:witness}. They take full
responsibility for the final manuscript.

\clearpage
\appendix

\section{Verification of the preparatory computations}\label{sec:prep}

The catalogue checks and the searches at orders 22 and 23 precede
the order-24 computation. We give the steps for repeating them.

\subsection{Regenerating the input catalogues}\label{sec:regen}
At every step test the chromatic number exactly, discard graphs
containing $J_4$, and keep one representative per isomorphism class.
For each noncritical $k$-chromatic graph, a vertex deletion leaves a
$k$-chromatic parent. For each critical one, deleting a maximum
independent set of size $a$ leaves a $(k-1)$-chromatic parent by
Lemma~\ref{lem:delete}. These two cases exhaust the possibilities.

\begin{enumerate}
\item Starting with the empty graph, generate all $J_4$-free graphs
through order 9 by adding one vertex with each neighborhood allowed
by Lemma~\ref{lem:cones}, including the empty one. Deleting any vertex
gives a parent from the preceding step, proving completeness by induction.

\item Generate the four-chromatic graphs of orders 9 through 12 in
increasing order. Use one-vertex extensions for the noncritical case.
In the critical case a largest color class gives $a\ge\lceil m/4\rceil$
at order $m$, so the three-chromatic parent has order $m-a\le9$.
Restore $a$ independent vertices by Lemmas~\ref{lem:cones}
and~\ref{lem:hall}, and check criticality by testing vertex deletions.
The resulting four-chromatic counts for orders 9 through 12 are
3, 61, 2,287, and 130,486, respectively~\cite{Hassan2023}.
For the critical graphs of order 13 in Section~\ref{sec:cores},
$a=4,5$ gives parent orders 9 and 8, respectively.

\item Start the five-chromatic recursion with the five graphs of
order 15 in \cite{Hassan2023}. At order $m=16$ or $17$,
Corollary~\ref{cor:alpha} and \eqref{eq:ramsey} give
$5\le a\le m-10$. For each $a$, use
Algorithm~\ref{alg:cores} with $D=2a-2$ on four-chromatic parents
of order $m-a$. The possible parent orders are 10, 11, and 12.
For the noncritical case use all legal one-vertex extensions of the
preceding five-chromatic catalogue.
\end{enumerate}

Filter the generated graphs and the input catalogues by the same
bounds from Section~\ref{sec:cores}. Compare the two sets of
canonical forms for equality. This tests coverage of isomorphism
classes even when the two enumerations use different vertex labels.

\subsection{Excluding orders 22 and 23}\label{sec:smaller}

Use \file{base16.g6} for the rows $(n(G),q)=(22,6),(23,7)$ of
Table~\ref{tab:branches} and \file{base17.g6} for $(23,6)$.
In each row keep every graph satisfying the bounds on $\alpha(B)$
and $\Delta(B)$. Run Algorithm~\ref{alg:extend} with $D=2q-2$.
The three searches yielded no candidate. The task identifiers
below refer to the subsequent search at order 24.

\clearpage
\section{Code and input catalogues}\label{sec:files}

\subsection{Release and file inventory}
\noindent
\begin{tabular}{@{}ll@{}}
Linux release & \file{FOLKMAN24-1.1.0-LINUX}\\
Protocol & \file{F24-STREAM-CANONICAL-2}\\
Source archive & \file{folkman24_linux_node3_32core.zip}\\
Results archive & \file{folkman24-results-20261006-.tar.gz}\\
\end{tabular}

\smallskip
\noindent Paths are relative to the release directory except for the audit report.

\begin{center}
\footnotesize
\begin{tabular}{@{}>{\raggedright\arraybackslash}p{.425\linewidth}>{\raggedright\arraybackslash}p{.54\linewidth}@{}}
\toprule
File & Role \\
\midrule
\file{folkman24.cpp} & Search driver, exact coloring, independent extension kernel, checkpoint and completion validation. \\
\file{pipeline.hpp} & Streamed decomposition, canonical one-vertex extensions, critical-core callbacks, outer restart cursor. \\
\file{critical_core.hpp} & Generation of five-chromatic, vertex-critical cores by independent-set extensions. \\
\file{bit_ops.hpp} & Portable population-count and bit-position operations for C++17. \\
\file{canonical_bridge24.c}, \file{nauty/} & Canonical labels, vertex orbits, and bundled nauty sources. \\
\file{check24.cpp}, \file{README_CHECK24.txt} & Separate candidate verifier and its documented status conventions. \\
\file{build_linux.sh}, \file{run_cluster.sh} & Offline compilation, preflight controls, fixed worker partitions, signals and runtime budget. \\
\file{folkman24_node3.pbs} & Torque/PBS job using 32 cores on one node. \\
\file{folkman24_check_node3.pbs}\newline \file{check_candidates.sh} & One-core candidate-verification submission and wrapper. \\
\file{folkman24_summary_node3.pbs}\newline \file{collect_results.sh} & One-core coverage merge and stopped-run archive collection. \\
\file{data/manifest.txt}, \file{SHA256SUMS.txt} & Pinned input identities and release-file checksums. \\
\file{validation/prepare/}, \file{validation/tests/} & Tests for canonical parents, streamed generation, and the launcher. \\
\file{folkman25_computation_audit.json} & Independent machine-readable audit of task coverage. \\
\bottomrule
\end{tabular}
\end{center}

The search uses C++17. The interface to \texttt{nauty} 2.8.8
uses C11. The build script sets \file{-O3}, \file{-pthread},
\file{WORDSIZE=32}, and \file{MAXN=32}. It checks for
\file{std::filesystem} and adds \file{-lstdc++fs} when required.
The launcher starts 32 single-threaded processes. The result
archive omits the machine specifications, compiler version,
operating-system release, and build logs.

\subsection{File identities and task numbering}\label{sec:catalogue}
The four input files in Computational result~\ref{comp:bases} use CRLF
line endings. Preserve these when checking the SHA-256 hashes.

\begin{center}
\small
\begin{tabular}{@{}l r p{.60\linewidth}@{}}
\toprule
Input file & Graphs & Use in the search \\
\midrule
\file{base16.g6} & 299 & Five-chromatic bases for family A. \\
\file{base17.g6} & 83,239 & Five-chromatic bases for families B and C. \\
\file{chi4_n12.g6} & 130,486 & Four-chromatic parents for families D and E. \\
\file{critical13.g6} & 281,105 & Four-vertex-critical parents for family F. \\
\bottomrule
\end{tabular}
\end{center}

\newpage
\noindent Each SHA-256 hash occupies two lines of 32 characters.
\begin{center}
\footnotesize
\begin{tabular}{@{}ll@{\qquad}ll@{}}
\toprule
\multicolumn{2}{@{}l}{\file{base16.g6}} & \multicolumn{2}{l@{}}{\file{base17.g6}}\\[-2pt]
\multicolumn{2}{@{}l}{\texttt{99aefceeefe994915b5bd8bb4dc976f8}} &
\multicolumn{2}{l@{}}{\texttt{ce63a2c4c5d126fd50cbf748e3175ff5}}\\[-2pt]
\multicolumn{2}{@{}l}{\texttt{be6bf0eddc29006de54322dbc871d4be}} &
\multicolumn{2}{l@{}}{\texttt{ca973f76c2a7adfeff64d7b4716da450}}\\
\midrule
\multicolumn{2}{@{}l}{\file{chi4_n12.g6}} & \multicolumn{2}{l@{}}{\file{critical13.g6}}\\[-2pt]
\multicolumn{2}{@{}l}{\texttt{a5d536c5874f26640332b166d8091385}} &
\multicolumn{2}{l@{}}{\texttt{c8f54f58afa235ebd28e2f488b07f52f}}\\[-2pt]
\multicolumn{2}{@{}l}{\texttt{f2c0bea459b2ab7498ddef51a20d0011}} &
\multicolumn{2}{l@{}}{\texttt{6f380a8217a6a4087c0f9b58c67fbbdc}}\\
\bottomrule
\end{tabular}
\end{center}
To compute the catalogue fingerprint, start with the protocol and append
each file name without \file{.g6} followed by its hash, in the order above.
End each field with a newline and hash the resulting string.
\begin{quote}\footnotesize\ttfamily
a5530956f2b64f164c8bb4f7615356aa\\
ed544d40d4cea092e407670e7fb9d9b5
\end{quote}
Job numbers are zero-based and follow the original input-line order.
The master list contains exactly 708,854 jobs.

\begin{center}
\footnotesize
\begin{tabular}{@{}clrrr@{}}
\toprule
Family & Implementation name & Inclusive job IDs & Jobs & Stored pair\\
\midrule
A & \file{direct16} & 0--298 & 299 & $(8,14)$\\
B & \file{direct17} & 299--83,537 & 83,239 & $(7,12)$\\
C & \file{extend17} & 83,538--166,776 & 83,239 & $(6,10)$\\
D & \file{critical18a6} & 166,777--297,262 & 130,486 & $(6,10)$\\
E & \file{extend12_critical18a5} & 297,263--427,748 & 130,486 & $(5,8)$\\
F & \file{critical18a5} & 427,749--708,853 & 281,105 & $(5,8)$\\
\bottomrule
\end{tabular}
\end{center}
For families A--D the stored pair is $(q,D)$ for the final
extension. For E and F it is $(a,D)=(5,8)$ for core generation.
All order-18 bases use $(q,D)=(6,10)$ at the last step.
An input eliminated by an initial test retains its job identifier.

\begingroup\small
\section{Search implementation and restart procedure}\label{sec:restart}

\subsection{Representing cones and testing colorability}

The program stores each cone as a bit mask. For each independent set,
a second mask marks the cones meeting it. Counting selected and available
bits gives the counts in Section~\ref{sec:prune}. The coloring routine
checks every edge before returning a coloring. It reports \file{SAT} for a coloring,
\file{UNSAT} for an exhausted search with no coloring, and
\file{CANCELLED} for an interrupted search.

\subsection{Generating and reusing bases}

The \texttt{nauty} interface returns the canonical graph and the
vertex orbits used in Section~\ref{sec:canon}. The generator passes
each intermediate core directly to the extension search. A cache
holds up to 16,384 previously exhausted canonical bases. A repeated
base whose entry has been removed is searched again.

\subsection{Checkpoints and completion records}

An inner \file{.state} checkpoint stores the depth-first search
stack and cumulative counts. Each stack entry records the chosen
cone, an initialization flag, the next option, a bit mask of
available cones, and the ordered options. An outer \file{.outer}
checkpoint records the position in the generator, counts of cores
produced and children completed, and a rolling SHA-256 hash of
the generated sequence. On restart the program checks the input
files, graph, job, protocol, and field ranges. It then replays
the generator and checks the hash before skipping the completed
part of the sequence.

The program attempts a checkpoint every 30 seconds. It writes a
temporary file and replaces the previous file atomically.
Each checkpoint and each \file{F24DONE 1} completion record ends
with a SHA-256 hash of its contents up to that point. After exhausting
a task, the worker records its identifier and \file{status=EXHAUSTED}.
Worker exit codes distinguish completion (0), a safe pause (130),
an error (2), and a candidate (3). Since the launcher accepts both
0 and 130 as orderly stops, the audit checks the individual completion
records.

\endgroup
\section{Validation and audit of the order-24 run}\label{sec:audit}

\subsection{Checks on the search software}

The validation tests of 5 October 2026 used MSVC C++17 and MSYS Bash.
The orbit rule recovered all 52 noncritical test graphs of order 10
and all 2,107 of order 11. Comparing vertex labels alone recovered
48 and 1,988, respectively. In the test of the generator, 61 parents
produced 64 calls to the extension routine in each of two modes.
Stopping after three calls correctly left the job open.
The files \file{validation/rechecked_canonical_parent.json} and
\file{validation/rechecked_stream_callback.json} record the results.

The self-tests included the graph $W$, a five-colorable vertex
deletion of $W$, a graph containing $J_4$, and explicit colorings.
They also tested cancellation during preparation and coloring,
rejection of damaged checkpoints, and the checker's time and
node limits. Job 166,966 gave the same counts in a continuous run
and a restarted run, with 18,619 extension nodes, 3,624 coloring calls,
and 74,038 coloring nodes. The launcher tests covered job assignment,
signal handling, pauses, restarts, directory locking, and the
reporting of errors and candidates.

\subsection{Independent archive and record checks}
The complete archive contains 116,811,627 compressed bytes and expands to
877,721,600 bytes. Its gzip CRC and length trailer both validate.
The compressed stream ends at the trailer. The archive SHA-256 is
\begin{quote}\footnotesize\ttfamily
1d30aca7b156559ed20ced09f0877733\\
afcfedca9b566078c60989dc94a2ae0c
\end{quote}
For every record the audit checked the checksum, protocol,
catalogue fingerprint, input graph, job range, family, and stored
parameters. The validated identifiers are exactly
$\{0,1,\ldots,708853\}$, each occurring once. The archive contains
no \file{.found} record.

Table~\ref{tab:results} gives the extension-node and coloring-call
counts. The following table records the corresponding coloring nodes
and the sum of elapsed times over the jobs in each family.
\begin{center}
\small
\begin{tabular}{@{}crr@{}}
\toprule
Family & Coloring nodes & Sum of job times (seconds)\\
\midrule
A & 56,153,936 & 12.895510\\
B & 281,387,233,109 & 85,244.163452\\
C & 37,393,056,703 & 193,651.989638\\
D & 716,582,283 & 4,296.961030\\
E & 251,913,986 & 39,206.719926\\
F & 461,972 & 875.130754\\
\midrule
Total & 319,805,401,989 & 323,287.860310\\
\bottomrule
\end{tabular}
\end{center}

The jobs took 89.80 hours in total. For PBS job \file{19975.mgt},
\file{results/cluster_status.txt} records 15,494 seconds of wall time
and exit code 0 for all workers. Worker $i\in[32]$ ran the jobs
$j\equiv i-1\pmod{32}$, giving 22,152 jobs each for workers 1--22
and 22,151 each for workers 23--32. These lists cover every identifier.

\section{Reproducing the order-24 computation}\label{sec:reproduce}

\subsection{Restoring the Zenodo files}
The Zenodo deposit linked in Section~\ref{sec:main} contains three
ZIP archives. Follow \file{README_PART01.txt} and
\file{README_PART02.txt} to restore the first two archives. Each has
nine segments, numbered \file{.001} to \file{.009}. Place the files in
one directory and run \file{restore_part01.py} and
\file{restore_part02.py} with Python 3.8 or later. On Windows,
\file{RESTORE_PART01.cmd} and \file{RESTORE_PART02.cmd} perform the
same steps. Check the reconstructed archives against the supplied
checksums. Extract both archives and
\file{folkman25_reproduction_part03.zip} to the same location, merging
their \file{folkman25_reproduction} directories.

Use the included \file{restore_results} utility to reconstruct the
raw results archive. The verification tools can check the original
records without a new cluster run. Compare the archive digest,
job identities, family totals, and worker assignments with
Appendices~\ref{sec:catalogue} and~\ref{sec:audit}.

\subsection{Running the search again}
Extract the release into a shared writable cluster directory.
Retain the input bytes, protocol, fixed job numbering, and modulo-32
partitioning. The main script requests
\file{nodes=node3:ppn=32}, queue \file{gentai}, and a 168-hour wall limit.
Adapt these settings to the local cluster, keeping the same 32 groups
and recording the new environment.

\begin{enumerate}
\item Check the release manifest and raw input hashes in
Appendix~\ref{sec:catalogue}. Preserve the complete source, bundled nauty,
input data, scripts, and validation material. Record the actual compiler,
OS, processor, build commands, and successful preflight outputs for the new run.
\item From the release directory on the login node, submit
\file{qsub folkman24_node3.pbs}. Compilation, controls, and search execute
on the allocated compute node. The default route builds
\file{bin/folkman24}, \file{bin/check24}, and the two control executables,
then runs 32 workers with \file{--machines 32}, distinct
\file{--machine 1} through \file{--machine 32}, and \file{--threads 1}.
\item Preserve \file{results/machine_001_of_032} through
\file{results/machine_032_of_032}. A new submission in the same directory
skips completed jobs with valid records and resumes unfinished
searches from their checkpoints. Running fewer workers processes
a subset of the same 32 groups. The launcher reserves the last
1,800 seconds for saving checkpoints and shutting down.
\item Once the workers stop, submit \file{qsub folkman24_summary_node3.pbs}.
Inspect \file{merged/coverage_report.txt} and
\file{merged/missing_jobs.txt}. Check each identifier and each
completion record as in Appendix~\ref{sec:audit}.
\item For any candidate, keep its \file{.g6} and \file{.found}
files and submit \file{qsub folkman24_check_node3.pbs}. The checker
inspects all four-vertex sets, computes the independence number,
tests five- and six-colorability, and verifies the colorings it
finds. The result \file{UNKNOWN} means that a resource limit was
reached. Set \file{F24_CHECK_NODES=0} and \file{F24_CHECK_SECONDS=0}
to run without these limits.
\item When the search stops, run \file{bash collect_results.sh}.
Keep the records, checkpoints, logs, and reports. Compute checksums
for the new archive and compare the coverage and candidate counts.
\end{enumerate}

\section{Universal coloring certificates}\label{sec:universal}

In Table~\ref{tab:universal} the graph6 records follow the order
in \file{thm4.g6} and \file{thm3.g6} of Hassan et al.~\cite{Hassan2023}.
Read the digits from vertex 0 to vertex $n-1$ for each graph of order $n$.
Check that the digits at the ends of each edge differ. Test all $2^n$ subsets
by conditions 1 and 2 of Lemma~\ref{lem:cones}. Each legal cone misses
a color, as required in Lemma~\ref{lem:universal15}.

\begin{table}[htbp]
\centering\small
\caption{Universal five-colorings for the five graphs of order 15
and universal four-colorings for the three graphs of order 9.}
\label{tab:universal}
\begin{tabular}{@{}cllr@{}}
\toprule
Graph & graph6 record & Coloring & Legal cones\\
\midrule
$H_1$ & \verb|N{eCIhJSaWEfIuKqDeG| & \texttt{123232331114445} & 292\\
$H_2$ & \verb|N?Cda\UYbaQbbMiX^_?| & \texttt{511122253423143} & 341\\
$H_3$ & \verb|N`A@GhBi[tXWNHZQJq?| & \texttt{351211231244523} & 390\\
$H_4$ & \verb|NwC[SIOSpRcuQXPiEWW| & \texttt{412342111233245} & 439\\
$H_5$ & \verb|N??MQkuMeHsiUHiQ~_?| & \texttt{445112234311323} & 393\\
\midrule
$B_1$ & \verb|HCrb`qi| & \texttt{111223433} & 88\\
$B_2$ & \verb|HCrbbqi| & \texttt{111322243} & 67\\
$B_3$ & \verb|HCpvbqk| & \texttt{111223334} & 48\\
\bottomrule
\end{tabular}
\end{table}

The file \file{validation/data/chi4_n9.g6} also contains the three
order-9 graphs. All cone counts include the empty set.

\section{Labels and checks for the 25-vertex graph}\label{sec:draw}

For the vertices of Section~\ref{sec:witness}, use the integer labels
\[
 \lambda(c)=0,\qquad \lambda(p_i^0)=2i-1,\qquad
 \lambda(p_i^1)=2i,\qquad \lambda(x_b)=9+j(b).
\]
The vertices in the
\href{https://www.cs.rochester.edu/~dnarvaez/folkmanj4/thm5.g6}{published graph6 file \texttt{thm5.g6}}%
~\cite{Hassan2023} are numbered from 0 to 24.
In that order, their images in the certificate labeling are
\[
\begin{aligned}
 (&0,9,23,22,20,16,24,10,11,13,17,12,14,\\
  &18,15,19,21,1,3,5,7,8,6,4,2).
\end{aligned}
\]
Applying this permutation to the published edge set gives exactly
the 116 edges defined in Section~\ref{sec:witness}.

The following six independent sets give a second proper six-coloring.
\begin{align*}
 &\{0,9,17,18,19,21\},\qquad \{1,3,5,7\},\qquad \{2,4,6,8\},\\
 &\{11,12,15,16\},\qquad \{10,13,14,22\},\qquad \{20,23,24\}.
\end{align*}

\noindent In Figure~\ref{fig:witness} the names \texttt{p0} through
\texttt{p24} follow the published vertex order. In the labeling
$\lambda$, a counterclockwise quarter-turn fixes 0 and permutes
the other vertices as follows, preserving all 116 edges.
\begin{align*}
 &(1\,3\,2\,4)\quad(5\,7\,6\,8)\quad(9\,14\,24\,19),\\
 &(10\,16\,23\,17)\quad(11\,13\,22\,20)\quad(12\,15\,21\,18).
\end{align*}


\clearpage
\begin{thebibliography}{99}

\bibitem{Angeltveit2026}
V. Angeltveit and B. D. McKay,
\href{https://doi.org/10.1002/jgt.70029}{$R(5,5)\le46$},
\emph{J. Graph Theory} \textbf{112} (2026), 198--208.

\bibitem{Bolze1981}
R. Bolze and H. Harborth,
The Ramsey number $r(K_4-x,K_5)$,
in \emph{The Theory and Applications of Graphs} (Kalamazoo, MI, 1980),
Wiley, New York, 1981, 109--116.

\bibitem{Brelaz1979}
D. Br\'elaz,
\href{https://doi.org/10.1145/359094.359101}{New methods to color the vertices of a graph},
\emph{Commun. ACM} \textbf{22} (1979), 251--256.

\bibitem{Chvatal1972}
V. Chv\'atal and F. Harary,
\href{https://doi.org/10.2140/pjm.1972.41.335}{Generalized Ramsey theory for graphs, III. Small off-diagonal numbers},
\emph{Pacific J. Math.} \textbf{41} (1972), 335--345.

\bibitem{Folkman1970}
J. Folkman,
\href{https://doi.org/10.1137/0118004}{Graphs with monochromatic complete subgraphs in every edge coloring},
\emph{SIAM J. Appl. Math.} \textbf{18} (1970), 19--24.

\bibitem{Goedgebeur2020}
J. Goedgebeur,
\href{https://doi.org/10.1002/jgt.22467}{On minimal triangle-free 6-chromatic graphs},
\emph{J. Graph Theory} \textbf{93} (2020), 34--48.

\bibitem{GHJM2023}
J. Goedgebeur, S. Huang, Y. Ju, and O. Merkel,
\href{https://doi.org/10.1016/j.tcs.2022.11.020}{Colouring graphs with no induced six-vertex path or diamond},
\emph{Theoret. Comput. Sci.} \textbf{941} (2023), 278--299.

\bibitem{Hassan2023}
Z. R. Hassan, Y. Jiang, D. E. Narv\'aez, S. Radziszowski, and X. Xu,
\href{https://doi.org/10.1007/s00373-023-02654-8}{On some generalized vertex Folkman numbers},
\emph{Graphs Combin.} \textbf{39} (2023), Article 62.
\href{https://www.cs.rochester.edu/~dnarvaez/folkmanj4/}{Accompanying graph data and code}.

\bibitem{Hassan2026}
Z. R. Hassan, S. Radziszowski, and S. Van Overberghe,
On small Folkman graphs arrowing $K_2$ or $K_3$,
\href{https://arxiv.org/abs/2605.16542}{arXiv:2605.16542} (2026).

\bibitem{KPS2023}
M. Kirchweger, T. Peitl, and S. Szeider,
\href{https://doi.org/10.24963/ijcai.2023/216}{Co-certificate learning with SAT modulo symmetries},
in \emph{Proc. 32nd International Joint Conference on Artificial Intelligence}
(IJCAI 2023), 1944--1953.

\bibitem{KS2024}
M. Kirchweger and S. Szeider,
\href{https://doi.org/10.1145/3670405}{SAT modulo symmetries for graph generation and enumeration},
\emph{ACM Trans. Comput. Logic} \textbf{25} (2024), Article 18.

\bibitem{Lathrop2011}
J. Lathrop and S. Radziszowski,
Computing the Folkman number $F_v(2,2,2,2,2;4)$,
\emph{J. Combin. Math. Combin. Comput.} \textbf{78} (2011), 119--128.

\bibitem{Li2025}
Z. Li, C. Duggan, C. Bright, and V. Ganesh,
\href{https://doi.org/10.24963/ijcai.2025/292}{Verified certificates via SAT and computer algebra systems for the Ramsey $R(3,8)$ and $R(3,9)$ problems},
in \emph{Proc. 34th International Joint Conference on Artificial Intelligence}
(IJCAI 2025), 2619--2627.

\bibitem{McKay1998}
B. D. McKay,
\href{https://doi.org/10.1006/jagm.1997.0898}{Isomorph-free exhaustive generation},
\emph{J. Algorithms} \textbf{26} (1998), 306--324.

\bibitem{McKayPiperno2014}
B. D. McKay and A. Piperno,
\href{https://doi.org/10.1016/j.jsc.2013.09.003}{Practical graph isomorphism, II},
\emph{J. Symbolic Comput.} \textbf{60} (2014), 94--112.

\bibitem{Radziszowski2026}
S. P. Radziszowski,
\href{https://doi.org/10.37236/21}{Small Ramsey numbers},
\emph{Electron. J. Combin.}, Dynamic Survey DS1, revision 18 (2026).

\bibitem{Ramsey2012}
D. S. Shetler, M. A. Wurtz, and S. P. Radziszowski,
\href{https://doi.org/10.1137/110846622}{On some multicolor Ramsey numbers involving $K_3+e$ and $K_4-e$},
\emph{SIAM J. Discrete Math.} \textbf{26} (2012), 1256--1264.

\bibitem{Xu2018}
X. Xu, M. Liang, and S. Radziszowski,
\href{https://doi.org/10.1007/s00373-018-1935-3}{On the nonexistence of some generalized Folkman numbers},
\emph{Graphs Combin.} \textbf{34} (2018), 1101--1110.

\end{thebibliography}
\end{document}